\documentclass[11pt]{article}

\usepackage[margin=1in]{geometry}
\usepackage{amsmath,amssymb,amsthm,mathtools,mathrsfs}
\usepackage{xcolor}
\usepackage{bm}
\usepackage{enumitem}
\usepackage{microtype}
\usepackage[hidelinks]{hyperref}

\newcommand{\eq}[2]{\begin{equation}\begin{split}#1\end{split}\label{#2}\end{equation}}
\newcommand{\eqnn}[1]{\begin{equation}\begin{split}#1\end{split}\nonumber\end{equation}}

\numberwithin{equation}{section}

\newtheorem{theorem}{Theorem}[section]

\newtheorem{corollary}[theorem]{Corollary}

\theoremstyle{remark}

\newcommand{\RM}{{\mathbb{R}}}

\newcommand{\ess}{\mathrm{ess}}
\newcommand{\spec}{\sigma}
\newcommand{\Span}{\operatorname{span}}
\newcommand{\Ker}{\operatorname{ker}}

\title{\textbf{Orbital Stability of Smooth { Solitary Waves} for the Novikov Equation: An Analytic Proof}}
 \author{%
Xijun Deng\textsuperscript{1}\qquad
St\'ephane Lafortune\textsuperscript{2}\thanks{Corresponding author.}\\[0.7em]
\small\textsuperscript{1}Department of Mathematics and Statistics, Hubei Minzu University, \\
\small Enshi, Hubei 445000, P. R. China\\
\small\href{mailto:xijundeng@yeah.net}{\texttt{xijundeng@yeah.net}}\\[0.5em]
\small\textsuperscript{2}Department of Mathematics, College of Charleston,\\
\small Charleston, SC 29401, USA\\
\small\href{mailto:lafortunes@cofc.edu}{\texttt{lafortunes@cofc.edu}}%
}
\date{}

\begin{document}

\maketitle

\begin{abstract}
The Novikov equation is a peakon equation that can be interpreted as a generalization of the Camassa--Holm equation with cubic nonlinearity. It admits both smooth solitons and peakons as solutions. The authors of \cite{EhrmanJohnsonLafortune2024} recently proved the orbital stability of the Novikov smooth { solitary waves} using a conserved Lyapunov functional for which the solutions are critical points. However, their proof relies on numerical evidence for two essential assumptions. The first concerns the spectrum of the Hessian, while the second concerns the monotonicity of an integral function with respect to a parameter of the problem. The latter condition is known as the {\sl Vakhitov--Kolokolov} criterion. In this paper, we prove analytically that both conditions hold, thus providing a fully analytical proof of orbital stability. The spectral analysis is performed using tools from dynamical systems, while the Vakhitov--Kolokolov criterion is verified by showing that the relevant integral can be evaluated explicitly.
\end{abstract}

\section{Introduction}

In this paper, we consider the Novikov equation
\begin{equation}\label{eq:Novikov}
u_t-u_{txx}
=
u^2u_{xxx}-4u^2u_x+3uu_xu_{xx},
\end{equation}
which is an integrable Camassa--Holm-type equation with cubic nonlinearity
\cite{Novikov2009,HoneWang2008}. It belongs to the broader class of peakon-type
equations originating with the Camassa--Holm equation \cite{CamassaHolm1993}.
In addition to peakons and multi-peakon solutions, the Novikov { equation} admits smooth soliton and multisoliton solutions on a nonzero background  \cite{Matsuno2013}.
Introducing the momentum density
\[
m=u-u_{xx},
\]
equation \eqref{eq:Novikov} takes the equivalent form
\begin{equation}\label{eq:1.2}
m_t+u^2m_x+3uu_xm=0.
\end{equation}

In this article, we are interested in the stability of the one-soliton solutions. These are traveling wave solutions obtained by the authors of \cite{EhrmanJohnsonLafortune2024}
in the following way. We seek traveling wave solutions of \eqref{eq:Novikov} of the form $u(x,t)=\phi(x-ct)$, which will correspond to stationary solutions of the PDE
\eq{
u_t-u_{xxt}-c(u_x-u_{xxx})+4u^2u_x=u^2u_{xxx}+3uu_xu_{xx}.
}{TW}
Moreover, the profile is required to have a constant end state
$$
\phi(x;k)\longrightarrow k
\qquad\text{as } |x|\to\infty,
$$
Then it is shown in \cite{EhrmanJohnsonLafortune2024} that  if {{$\phi^2<c$,}} we have
\begin{equation}\label{eq:1.5}
\frac12(\phi')^2
=
E+\frac12\phi^2
-
\frac{a\phi}{c\sqrt{c-\phi^2}},
\end{equation}
with
\begin{equation}\label{eq:1.6}
E=\frac{k^2(c-2k^2)}{2c},\;\;\;a=k(c-k^2)^{3/2}.
\end{equation}
We then have the following existence theorem.
\begin{theorem}[\cite{EhrmanJohnsonLafortune2024}]
\label{exth}
For each fixed $c>0$ and  $0<k < \frac{\sqrt{c}}{2}$ there exists a unique, smooth solitary wave solution $u(x,t)=\phi(x-ct)$
of \eqref{eq:Novikov} which satisfies the conditions
\[
k<\phi(x)<\sqrt{c}~~{\rm and}~~\mu(x)\equiv \phi(x)-\phi''(x)>0~~{\rm for ~all}~~x\in\mathbb{R},
\]
and
$$\phi, \mu\longrightarrow k\text{ as }|x|\to\infty\text{ along with }\phi'(0){=\mu'(0)}=0.
$$
 Further, we note that $\phi$ is even and monotonically decreasing on $(0,\infty)$.
\end{theorem}

 The momentum profile $\mu$ associated to the solution of Theorem \ref{exth}
satisfies \cite{EhrmanJohnsonLafortune2024}
\begin{equation}\label{eq:1.3}
\mu=\phi-\phi''=\frac{a}{(c-\phi^2)^{3/2}},
\end{equation}
where $a$ is given by \eqref{eq:1.6}.
The profile $\phi$ can be {{obtained}} from $\mu$ through
\begin{equation}\label{eq:new-f-relations}
\phi= (1-\partial_x^2)^{-1}\mu.
\end{equation}

The authors of
\cite{EhrmanJohnsonLafortune2024} studied the orbital stability of this family of smooth solitary waves. Their analysis is formulated in the momentum
variable and is based on a variational characterization of the solitary waves.
The stability theorem in \cite{EhrmanJohnsonLafortune2024} is rigorous, but is
conditional on two important assumptions that were supported by numerical evidence only. The
first concerns the spectrum of the variational Hessian operator $\mathcal L$: one requires
exactly one simple negative eigenvalue, a simple kernel generated by translation,
and otherwise positive spectrum bounded away from zero. The second is a strict
slope condition for a conserved functional evaluated along the solitary-wave branch.

For a fixed $k>0$, we define the set
\[
X_k\equiv \left\{m-k\in H^1(\RM):m(x)>0~{\rm for~all}~x\in\RM\right\}
\]
and consider the conserved quantities for $m\in X_k$ as
$$
\mathcal{E}(m)\equiv \int_\RM\left(m(1-\partial_x^2)^{-1}m-k^2\right)dx,~~F_1(m)\equiv \int_\RM\left(m^{2/3}-k^{2/3}\right)dx
$$
and
$$
F_2(m)\equiv \int_\RM\left(m^{-8/3}m_x^2+9\left(m^{-2/3}-k^{-2/3}\right)\right)dx.
$$
Then it was shown in \cite{EhrmanJohnsonLafortune2024} that the momentum profile $\mu$ is a critical point of the action functional $\Lambda$
$$
\Lambda(m)\equiv \omega_0\mathcal{E}(m)+\omega_1 F_1(m)+ F_2(m),~~m\in X_k
$$
where
\begin{equation}\label{e:Lmult}
%\omega_1=a^{-2/3}c(2E+c)~~{\rm and}~~\omega_2=\frac{a^{2/3}}{9}.
\omega_0=-9a^{-2/3}~~{\rm and}~~\omega_1=9ca^{-4/3}(2E+c).
\end{equation}

The first condition concerns the spectrum of the Hessian ${\mathcal L}=\Lambda''(\mu)$, which is given by \cite{EhrmanJohnsonLafortune2024} as
\begin{equation}\label{eq:1.7}
\mathcal L
=
-(2\mu^{-8/3}\partial_x)'
+
G
-
\alpha (1-\partial_x^2)^{-1},\;\;\alpha\equiv 18a^{-2/3}>0,
%{\yellow{\;\;\;\rm{D}(\mathcal L)
%=H^2(\RM),
%}}
\end{equation}
where
{\begin{equation}\label{eq:G-explicit}
G
\equiv
\frac{2}{9}
\left(
24\mu''\mu^{-11/3}
-44(\mu')^2\mu^{-14/3}
+45\mu^{-8/3}
-\omega_1\mu^{-4/3}
\right),
\end{equation}}
{\noindent} where $\omega_1$ is given in \eqref{e:Lmult} and $\mathcal L$ acts on $L^2(\RM)$ with domain
$D(\mathcal L)=H^2(\RM)$.

Our first result is the following theorem. The information about the spectrum of $\mathcal L$ it contains is essential for the proof for the stability and the authors of \cite{EhrmanJohnsonLafortune2024}
only give numerical evidence of it being true through computations of the Evans function. In this article, we prove it analytically in Section \ref{sec:spectral}.
\begin{theorem}
\label{thm:spectral}
Let $c>0$ and $0<k<\frac{\sqrt c}{2}$, and let $\mu=\mu(\cdot;k,c)$ denote the corresponding smooth positive-momentum
solitary-wave profile. Then $\mathcal L$ has exactly one simple negative eigenvalue
$\lambda_-<0$, and
\[
\Ker\mathcal L=\Span\{\mu'\}.
\]
\end{theorem}
Note that by translation invariance, we have that
$$
\mathcal L \mu'=0.
$$
Thus we know that $\mu'$ is in the kernel. What needs to be proven concerning the kernel thus is the fact that it is only one-dimensional.  Also, the essential spectrum of $\mathcal L$ was computed in
\cite{EhrmanJohnsonLafortune2024} as
\begin{equation}\label{eq:1.10}
\spec_{\ess}(\mathcal L)
=
[\sigma_0,\infty),
\qquad
\sigma_0
=
\frac{8(c-4k^2)}
{(c-k^2)k^{8/3}}
>0.
\end{equation}

The other result only shown numerically in \cite{EhrmanJohnsonLafortune2024}  concerns the so-called {\sl{Vakhitov--Kolokolov }} criterion.  Define
\begin{equation}\label{eq:1.13}
F(m)\equiv E(m)-3k^{4/3}F_1(m).
\end{equation}
Its gradient at the solitary wave is
\begin{equation}\label{eq:1.14}
\eta_0
\equiv
\frac{\delta F}{\delta m}(\mu)
=
2(1-\partial_x^2)^{-1}\mu
-
2k^{4/3}\mu^{-1/3}.
\end{equation}
The parameter identity established in
\cite{EhrmanJohnsonLafortune2024} is
\begin{equation}\label{eq:1.15}
\mathcal L(k\mu_k-\mu)
=
\frac{18c}
{k^{2/3}(c-k^2)^2}
\eta_0,
\end{equation}
where $\mu_k$ denotes the derivative of $\mu$ with respect to $k$.
We next introduce the branch function
\begin{equation}\label{eq:1.16}
{\mathcal{F}_c(k)}\equiv F(\mu(\cdot;k,c)).
\end{equation}
Then the authors of \cite{EhrmanJohnsonLafortune2024} use \eqref{eq:1.15} to prove that
\begin{equation}\label{eq:1.17}
\left\langle
\mathcal L^{-1}\eta_0,\eta_0
\right\rangle
=
\frac{k^{11/3}(c-k^2)^2}{18c}
\frac{d}{dk}
\left[
k^{-2}{\mathcal{F}_c(k)}
\right].
\end{equation}
The inverse is taken on $\Ker(\mathcal L)^\perp$; see
\cite[Lemma~4.8]{EhrmanJohnsonLafortune2024}. The Vakhitov--Kolokolov criterion \cite{VakhitovKolokolov1973}
\eq{
\left\langle
\mathcal L^{-1}\eta_0,\eta_0
\right\rangle<0}{VK}
 necessary for obtaining stability is a consequence of the following theorem.
\begin{theorem}
\label{thm:slope}
For every $c>0, \quad 0<k<\frac{\sqrt c}{2}$,
one has
\[
{\mathcal{F}_c(k)}>0,
\qquad
{\mathcal{F}_c'(k)}<0.
\]
In particular,
\[
\frac{d}{dk}\left[k^{-2}{\mathcal{F}_c(k)}\right]<0.
\]
\end{theorem}
The authors of \cite{EhrmanJohnsonLafortune2024} only provide numerical evidence for the result above. Here, in this article, we show it analytically in Section \ref{sec:slope}.

 Combining these results with the existing orbital-stability theorem establishes orbital stability as defined in
\cite{EhrmanJohnsonLafortune2024}. However, our result no longer {depends} on numerical evidence,
as the two conditions are now proved analytically. We state the stability result as a corollary in Section \ref{sec:stability}.

Thus the new content of the present paper is the analytic verification of these two hypotheses.
The proof of Theorem~\ref{thm:spectral} in Section \ref{sec:spectral} begins with the parity decomposition of
$\mathcal L$. The odd sector admits a positive ground-state representation with
kernel generated by translation. In the even sector we write the operator as a rank-one perturbation of an
operator related to the odd realization. The spectral analysis is done first on the operator related to the odd realization. Then { the rank-one perturbation is shown to preserve the Morse index and invertibility}. As we discuss in Section \ref{sec:stability}, our operator differs from
the Hessians obtained previously in the literature for peakon equations by the fact that it includes both a second-order and a nonlocal term. This makes the spectral analysis particularly challenging and we hope that our method can be replicated for other peakon equations.
The proof of Theorem~\ref{thm:slope} in Section \ref{sec:slope} is independent of the spectral argument.
After scaling to $c=1$, elementary changes of variables factor both the profile
energy and the numerator of the variational quadrature. The resulting integral can
be evaluated exactly, producing the logarithmic expression. Positivity and strict monotonicity of ${\mathcal{F}_c(k)}$ then follow by direct
differentiation.
Section \ref{sec:stability} is dedicated to conclusions and discussions.

\section{Proof of Theorem~\ref{thm:spectral}}
\label{sec:spectral}

In this section, we prove Theorem~\ref{thm:spectral}, that is we prove that the operator $\mathcal L$ in \eqref{eq:1.7} has a one-dimensional kernel spanned by $\mu'$, with $\mu$ given in \eqref{eq:1.3}, and that it has
only one negative eigenvalue.

Because all coefficients of $\mathcal L$ are even,{
\[
\sigma(\mathcal L)=\sigma(\mathcal L_{\rm even})\cup\sigma(\mathcal L_{\rm odd}),
\]
where $\mathcal L_{\rm even}$ and $\mathcal L_{\rm odd}$ are two operators that are realizations of the operator $\mathcal L$ defined on $\mathbb{R}^+$ for, respectively, Neumann and Dirichlet conditions.
The argument thus has two parts.}  First, for the odd
sector, we prove that the odd realization of the operator on the positive half line  is nonnegative and its kernel is generated by translation.  Second, in the
even case
we introduce an auxiliary Neumann operator that has
Morse index one and trivial kernel.  The even Hessian is then shown to be a rank-one
perturbation of that auxiliary operator; a scalar comparison argument determines
the sign of the rank-one determinant.

%Throughout this section we work on $\mathbb R_+=(0,\infty)$ and write
%\[
%g=-\mu'>0,\qquad s=-\phi'>0.
%\]
%Differentiating
%\[
%\mu=\frac{a}{(c-\phi^2)^{3/2}}
%\]
%gives
%\[
%\mu'=\frac{3a\phi\phi'}{(c-\phi^2)^{5/2}}.
%\]
%Hence, with
%\[
%f\equiv \frac{(c-\phi^2)^{5/2}}{3a\phi},
%\]
%we have
%\begin{equation}\label{eq:new-f-relations}
%s=fg,\qquad (1-\partial_x^2)s=g.
%\end{equation}
%Moreover, the identity $\mathcal L\mu'=0$ becomes
%\begin{equation}\label{eq:new-translation-system}
%-(pg')'+Gg-\alpha s=0.
%\end{equation}
%
%Because all coefficients of $\mathcal L$ are even,
%\[
%\mathcal L=\mathcal L_{\rm even}\oplus\mathcal L_{\rm odd}.
%\]
%The two restrictions are unitarily equivalent to the Neumann and Dirichlet
%half-line realizations, respectively.
%
%
Note that we can use a different expression than the one given in \eqref{eq:G-explicit} for the potential $G$ part of the operator $\mathcal L$ as defined in \eqref{eq:1.7}.
Indeed, the potential $G$ is also determined by the second variation of the
action. Translation invariance yields
\begin{equation}\label{eq:1.9}
\mathcal L\mu'=0.
\end{equation}
The potential $G$ is obtained from \eqref{eq:1.9} using \eqref{eq:new-f-relations}. For $x>0$, where $\mu'(x)\neq0$, the translational identity gives
{{\begin{equation}\label{Gi} G(x) = \frac{ \bigl(2\mu(x)^{-8/3}\mu''(x)\bigr)' +\alpha\phi'(x) }{ \mu'(x) }, \qquad x>0. \end{equation}}}

%

% Replacement for Section 2.1 of the manuscript
% Replacement for Section 2.1 of the manuscript
\subsection{The odd part}
\label{subsec:odd-sector}

We consider the eigenvalue problem for odd eigenfunctions by turning to the following operator defined on the half positive real line with Dirichlet boundary condition
\begin{equation}\label{eq:odd-operator}
\mathcal L_{\rm odd}
=
-\bigl(2\mu^{-8/3}\partial_x\bigr)'
+G-\alpha (1-\partial_x^2)^{-1}_D,
\quad\text{on }L^2(\mathbb R_+),
\qquad
v(0)=0,\qquad \alpha\equiv18a^{-2/3},
\end{equation}
where the subscript $D$ means that the inverse is taken with the Dirichlet
boundary condition at $x=0$, $G$ is given by \eqref{Gi} for $x>0$, and $\mathcal{L_{\rm odd}}$ has domain $H_0^2(\RM_+)$.

Since $\mu$ is even and strictly decreasing on $(0,\infty)$,
\begin{equation}\label{eq:mu-prime-sign}
\mu'(0)=0,
\qquad
\mu'(x)<0\quad (x>0).
\end{equation}
Thus $\mu'$ satisfies the Dirichlet condition.

The Green kernel of $(1-\partial_x^2)^{-1}_D$ is
$$
K_D(x,y)
=
\frac12\left(e^{-|x-y|}-e^{-(x+y)}\right),
\qquad x,y>0.
$$
It is symmetric and strictly positive. We first study the term $\phi'/\mu'-(1-\partial_x^2)^{-1}_D$ in the expression for the operator $\mathcal L_{\rm odd}$ given in
\eqref{eq:odd-operator}. For every $v\in C_c^\infty(0,\infty)$,
\begin{align}
\int_0^\infty \frac{\phi'}{\mu'}v^2\,dx
-\langle (1-\partial_x^2)^{-1}_Dv,v\rangle =
\frac12\iint_{\mathbb R_+^2}
K_D(x,y)\,\mu'(x)\mu'(y)
\left(
\frac{v(x)}{\mu'(x)}-
\frac{v(y)}{\mu'(y)}
\right)^2dx\,dy
\geq0.
\label{eq:nonlocal-positive-concrete}
\end{align}
Here $C_c^\infty(0,\infty)$ denotes the set of smooth functions whose support is a compact subset of $(0,\infty)$.
To verify this identity, use the fact that $(1-\partial_x^2)\phi'=\mu'$ to write
\[
\frac{\phi'(x)}{\mu'(x)}
=
\frac{1}{\mu'(x)}
\int_0^\infty K_D(x,y)\mu'(y)\,dy,
\]
then interchange $x$ and $y$, average the two expressions, and subtract
$\langle (1-\partial_x^2)^{-1}_Dv,v\rangle$. Notice that
$\mu'(x)\mu'(y)>0$ for $x,y>0$ by \eqref{eq:mu-prime-sign} , so the right-hand side of
\eqref{eq:nonlocal-positive-concrete} is nonnegative. Equality holds only
when $v/\mu'$ is constant. Consequently,
$$
\frac{\phi'}{\mu'}-(1-\partial_x^2)^{-1}_D\geq0,
\qquad
\ker\left(\frac{\phi'}{\mu'}-(1-\partial_x^2)^{-1}_D\right)
=\operatorname{span}\{\mu'\}.
$$

We now consider the other part of $\mathcal L_{\rm odd}$ given by
\begin{equation}\label{eq:local-odd-concrete}
-\bigl(2\mu^{-8/3}\partial_x\bigr)'
+G-\alpha\frac{\phi'}{\mu'}.
\end{equation}
From the expression for $G$ given in \eqref{Gi}, it follows that the operator in \eqref{eq:local-odd-concrete} annihilates $\mu'$.
We use the ground-state transformation (see \cite[Theorem 2.3]{LenzStollmannVeselic}) with the positive function $-\mu'$\footnote{note that $\mu'(x)\neq0$ for $x>0$ by \eqref{eq:mu-prime-sign}.}. More precisely, we  make the change of variable
\[ \xi\equiv\frac{v}{\mu'},\quad v=\mu'\xi, \quad v'=\mu''\xi+\mu'\xi'. \]
We substitute these expressions into the quadratic form.
Using integration by parts,  the boundary conditions $v(0)=\mu'(0)=0$, and the fact that the operator in \eqref{eq:local-odd-concrete} annihilates $\mu'$,
the terms containing $\xi^2$ then cancel  and we obtain
\eqnn{ \int_0^\infty \left[ \right.&\left.2\mu^{-8/3}(v')^2 + \left(G-\alpha\frac{\phi'}{\mu'}\right)v^2 \right]dx = \int_0^\infty \left[ 2\mu^{-8/3}(\mu'\xi'+\mu''\xi)^2 + \left(G-\alpha\frac{\phi'}{\mu'}\right)\mu'^2\xi^2 \right]dx\\
& = \int_0^\infty \left[ 2\mu^{-8/3}(\mu'^2\xi'^2+2\mu'\mu''\xi\xi') + \left(2\mu^{-8/3}\mu''^2+\left(G-\alpha\frac{\phi'}{\mu'}\right)\mu'^2\right)\xi^2 \right]dx\\
& = \int_0^\infty \left[ 2\mu^{-8/3}(\mu'^2\xi'^2+2\mu'\mu''\xi\xi') -4\mu^{-8/3}\mu''\mu'\xi\xi'+ \underbrace{\left(-2(\mu^{-8/3}\mu'')'+\left(G-\alpha\frac{\phi'}{\mu'}\right)\mu'\right)}_{=0}\mu'\xi^2 \right]dx\\
& = \int_0^\infty 2\mu^{-8/3}\xi'^2\mu'^2 dx= \int_0^\infty 2\mu^{-8/3}\mu'^2 \left(\frac{v}{\mu'}\right)'^{2}dx \geq0.}
Thus
\eq{ \int_0^\infty \left[ \right.&\left.2\mu^{-8/3}(v')^2 + \left(G-\alpha\frac{\phi'}{\mu'}\right)v^2 \right]dx =  \int_0^\infty 2\mu^{-8/3}\mu'^2 \left(\frac{v}{\mu'}\right)'^{2}dx \geq0. }{eq:local-ground-state-concrete}
 Equality in
\eqref{eq:local-ground-state-concrete} holds if and only if
$v$ is a constant multiple of
$\mu'$. Thus the operator \eqref{eq:local-odd-concrete} is
nonnegative and has kernel $\operatorname{span}\{\mu'\}$.

Finally, the exact operator in \eqref{eq:odd-operator} decomposes as
\begin{equation}\label{eq:odd-direct-decomposition}
\mathcal L_{\rm odd}
=
\left[
-\bigl(2\mu^{-8/3}\partial_x\bigr)'
+G-
\alpha\frac{\phi'}{\mu'}
\right]
+
\alpha\left(
\frac{\phi'}{\mu'}-(1-\partial_x^2)^{-1}_D
\right).
\end{equation}
Combining \eqref{eq:nonlocal-positive-concrete}, \eqref{eq:local-ground-state-concrete}, and \eqref{eq:odd-direct-decomposition}, we obtain $ \langle \mathcal L_{\rm odd}v,v\rangle\geq0$. Equality holds if and only if $v\in\operatorname{span}\{\mu'\}$. Since the identities were established initially on $C_c^\infty(0,\infty)$, they extend to the full Dirichlet form domain by density and closedness of the quadratic form. Therefore, \begin{equation}\label{eq:odd-final-concrete} \mathcal L_{\rm odd}\geq0, \qquad \ker\mathcal L_{\rm odd} = \operatorname{span}\{\mu'\}. \end{equation}

\subsection{The even realization}
\label{subsec:even-sector}

We now consider
$$
\mathcal L_{\rm even}
=
-\bigl(2\mu^{-8/3}\partial_x\bigr)'
+G-\alpha(1-\partial_x^2)^{-1}_N,
\qquad v'(0)=0,
$$
where the subscript $N$ denotes the inverse with the Neumann condition at
$x=0$, and $\mathcal{L_{\rm even}}$ has domain
$
H_N^2(\mathbb R_+)
=\{v\in H^2(\mathbb R_+):v'(0)=0\}.
$

We prove that
$$
n(\mathcal L_{\rm even})=1,
\qquad
\ker\mathcal L_{\rm even}=\{0\}.
$$

We first introduce the  operator
\eq{
A
=
-\bigl(2\mu^{-8/3}\partial_x\bigr)'
+G-\alpha(1-\partial_x^2)^{-1}_D,
\qquad v'(0)=0.
}{Adef}
The operators $\mathcal L_{\rm odd}$ from \eqref{eq:odd-operator} and $A$
have the same  expression but different boundary conditions. We will use what we obtained in \eqref{eq:odd-final-concrete} for $\mathcal L_{\rm odd}$ to study $A$.

The quadratic form associated to $A$ is
\begin{equation}\label{eq:QA-scalar}
Q_A[v]
=
\int_0^\infty
\left[2\mu^{-8/3}(v')^2+Gv^2\right]dx
-\alpha\left\langle(1-\partial_x^2)^{-1}_Dv,v\right\rangle.
\end{equation}
If we impose in addition $v(0)=0$, then \eqref{eq:QA-scalar} is precisely
the quadratic form of $\mathcal L_{\rm odd}$. Hence, by
\eqref{eq:odd-final-concrete}, we have
\[
Q_A[v]\geq0,
\qquad
\ker\bigl(Q_A|_{H_0^1(\mathbb R_+)}\bigr)
=\operatorname{span}\{\mu'\}.
\]
We now remove the single condition $v(0)=0$.
Since $H_0^1(\mathbb{R}_+)$ has codimension one in $H^1(\mathbb{R}_+)$, the min-max principle \cite[Chapter XIII, Section 1]{ReedSimonIV} implies that $n(A)\leq 1$.
In other words, removing one boundary condition can create at most one negative
direction.

We next show that $A$ has trivial kernel. Suppose that $Av=0$ and set
\[ w=(1-\partial_x^2)^{-1}_Dv. \]
We compare $v$ with the function $-\mu'$,  which satisfies the  equation for $A(-\mu')=0$  due to translation invariance. Applying the Sturm--Liouville Lagrange identity to the equations $Av=0$
satisfied by $v$ and $-\mu'$ gives a remainder involving the nonlocal terms. Indeed,
\eq{
vA(-\mu')-(-\mu')Av&=-v\bigl(2\mu^{-8/3}(-\mu'')\bigr)'+(-\mu')\bigl(2\mu^{-8/3}v'\bigr)'-v\alpha(1-\partial_x^2)^{-1}_D(-\mu)+(-\mu')\alpha(1-\partial_x^2)^{-1}_Dv\\
&=\frac{d}{dx} \left\{ 2\mu^{-8/3}\bigl[(-\mu')v'-(-\mu'')v\bigr]\right\}-v\alpha(1-\partial_x^2)^{-1}_D(-\mu')+(-\mu')\alpha(1-\partial_x^2)^{-1}_Dv,
}{LIc}
where we used the expression for $A$ given in \eqref{Adef}.
The remainder can itself be written as an exact derivative by using
\[ w=(1-\partial_x^2)^{-1}_Dv, \qquad -\phi'=(1-\partial_x^2)^{-1}_D(-\mu'), \]
and
\eq{ -w''+w=v, \qquad -(-\phi')''+(-\phi')=-\mu'.}{wdef}
By doing so, the remainder term becomes
\eq{
-v\alpha(1-\partial_x^2)^{-1}_D(-\mu')+(-\mu')\alpha(1-\partial_x^2)^{-1}_Dv&=\alpha\bigl[-(-w''+w)(-\phi')+(-(-\phi')''+(-\phi'))w\bigr]\\
&=\alpha\bigl[w''(-\phi')-(-\phi')''w\bigr].
}{rem}
Adding the two identities \eqref{LIc} and \eqref{rem} therefore gives
\begin{equation}\label{eq:constant-bracket-direct} \frac{d}{dx} \left\{ 2\mu^{-8/3}\bigl[(-\mu')v'-(-\mu'')v\bigr] +\alpha\bigl[(-\phi')w'-(-\phi'')w\bigr] \right\}=0. \end{equation}

The expression in braces vanishes at infinity and hence vanishes everywhere.
Evaluating it at $x=0$, using the boundary conditions
$v'(0)=w(0)=\mu'(0)=\phi'(0)=0$, gives
\[
-2\mu(0)^{-8/3}\mu''(0)v(0)=0.
\]
Thus $v(0)=0$. Since the kernel of $\mathcal L_{\rm odd}$ is given by \eqref{eq:odd-final-concrete}, we have that
$(v,w)=C(-\mu',-\phi')$. The condition $v'(0)=0$ yields
$C(-\mu''(0))=0$, and hence $C=0$. Consequently,
\begin{equation}\label{eq:A-kernel-direct}
\ker A=\{0\}.
\end{equation}
Since $A$ and $\mathcal L_{\rm even}$ differ by a compact operator (see \eqref{eq:even-from-A-direct} below),
they have the same essential spectrum. Hence $\sigma_{\rm ess}(A) = \sigma_{\rm ess}(\mathcal L_{\rm even}) \subset [\sigma_0,\infty), \sigma_0>0$, from the essential spectrum of $\mathcal L$ given in \eqref{eq:1.10}. Together with \eqref{eq:A-kernel-direct} and the self-adjointness of $A$, this implies  $0\in\rho(A)$. Thus $A^{-1}$ exists and is bounded.

The Dirichlet and Neumann Green kernels satisfy
\[
K_N(x,y)-K_D(x,y)=e^{-x}e^{-y}.
\]
Thus $\mathcal L_{\rm even}$ and $A$ differ by a rank-one compact operator:
\begin{equation}\label{eq:even-from-A-direct}
\mathcal L_{\rm even}
=A-\alpha e^{-x}\langle e^{-x},\cdot\rangle.
\end{equation}
We will prove that this perturbation to $A$ does not introduce an additional nonpositive eigenvalue, thus proving that the kernel and {the dimensions of the negative spectral subspaces of $\mathcal L_{\rm even}$ and $A$ are the same.
Consider the norm-resolvent continuous family of self-adjoint operators
\[
L_t=A-t\alpha e^{-x}\langle e^{-x},\cdot\rangle,
\qquad 0\leq t\leq1.
\]
We first verify norm-resolvent continuity. Since $L_t$ is self-adjoint, $i\in\rho(L_t)$ and $\|(L_t-i)^{-1}\|\leq1$. By the resolvent identity,
$$
(L_t-i)^{-1}-(L_s-i)^{-1}
=(L_t-i)^{-1}(L_s-L_t)(L_s-i)^{-1}.
$$
This implies \[
\begin{aligned}
\|(L_t-i)^{-1}-(L_s-i)^{-1}\|
&\leq\|L_s-L_t\|\\
&=|t-s|\alpha\|e^{-x}\|_{L^2(0,\infty)}^2
=\frac{\alpha}{2}|t-s|.
\end{aligned}
\]
Thus $\|(L_t-i)^{-1}-(L_s-i)^{-1}\|\to0$ as $t\to s$, proving norm-resolvent continuity.

Now, if $L_tv=0$ for some $v\neq0$, then
\[
v=t\alpha A^{-1}e^{-x}\langle e^{-x},v\rangle.
\]
From the equation above, the scalar product $\langle e^{-x},v\rangle$ cannot vanish, since otherwise $v=0$. Thus, we take the
inner product with $e^{-x}$ and obtain
\[
1=t\alpha\langle A^{-1}e^{-x},e^{-x}\rangle.
\]
Therefore, if
\[
\Delta=1-\alpha\left\langle A^{-1}e^{-x},e^{-x}\right\rangle>0,
\]
then $0\notin\sigma(L_t)$ for every $t\in[0,1]$.
Since $L_t$ is norm-resolvent continuous, its negative spectral projections depend continuously on $t$  \cite[Theorem VIII.23]{ReedSimon}. Then if $0$ is not an eigenvalue of $L_t$ for any $t\in[0,1]$, then the number of negative eigenvalues $n(L_t)$ is constant. Hence
\[
n(\mathcal L_{\rm even})=n(A),
\qquad
\ker\mathcal L_{\rm even}=\{0\}.
\]

It remains to prove that $\Delta>0$. This reduction of a rank-one perturbation problem to a scalar condition is a special case of the Birman--Schwinger principle; see \cite[Corollary 4.6(i)--(ii)]{Behrndt2022}. 

{{Since we cannot compute $\Delta$ explicitly, our strategy
for proving that $\Delta>0$ is to introduce a coupled system
that admits a solution involving $A^{-1}e^{-x}$.
This system also admits the solution associated with
translation, $(\mu',\phi')$.
We then use reduction of order to reduce this four-dimensional
system to a scalar second-order equation.
From that equation, we are able to extract the condition $\Delta>0$.}
Set
\eq{
z=A^{-1}e^{-x},
\qquad
\rho=(1-\partial_x^2)^{-1}_Dz+\frac1\alpha e^{-x}.
}{zrd}
Then
\begin{equation}\label{eq:z-rho-system-direct}
\begin{cases}
-\bigl(2\mu^{-8/3}z'\bigr)'+Gz-\alpha\rho=0,\\[0.3em]
-\rho''+\rho-z=0,
\end{cases}
\end{equation}
with
$$
z'(0)=0,
\qquad
\rho(0)=\frac1\alpha,
\qquad
\rho'(0)=-\frac{\Delta}{\alpha}.
$$
where the values for $z'(0)$ and $\rho(0)$ come from the boundary {conditions}. As for $\rho'(0)$, multiplying the second equation of \eqref{eq:z-rho-system-direct} by $e^{-x}$ and integrating by parts gives
\[ \int_0^\infty e^{-x}z(x)\,dx = \int_0^\infty e^{-x}(-\rho''+\rho)\,dx = \rho'(0)+\frac1\alpha. \]
Thus proving $\Delta>0$ is equivalent to proving $ \rho'(0)<0$.

Since the Lagrange identity \eqref{eq:constant-bracket-direct} follows from the coupled equations associated to $Av=0$ for the variables $v$ and $w$, with the equation for $w$  given in \eqref{wdef}, it also applies to the solution pairs $(z,\rho)$ and $(-\mu',-\phi')$ of \eqref{eq:z-rho-system-direct}.
Applying that identity  to $(z,\rho)$ and the solution $(-\mu',-\phi')$, and evaluating at $x=0$, gives
$$
z(0)
=-\frac{\phi''(0)}{2\mu(0)^{-8/3}(\mu''(0))}<0.
$$

% [Unchanged text before the definition of d is omitted in this replacement file.]

We next compare the solution pair $(z,\rho)$ with the translation pair
$(-\mu',-\phi')$. Since $-\mu'$ and $-\phi'$ are positive on
$(0,\infty)$, the two pairs may be compared through the componentwise ratios
$\rho/(-\phi')$ and $z/(-\mu')$. Their difference
\begin{equation}\label{eq:d-direct}
d=\frac{\rho}{-\phi'}-\frac{z}{-\mu'}
\end{equation}
measures the mismatch between $(z,\rho)$ and the translation pair.

 The motivation for introducing $d$ in \eqref{eq:d-direct} comes from using the reduction-of-order method.
 Substituting $z=U\mu'$ and $\rho=V\phi'$ into \eqref{eq:z-rho-system-direct}, and using the fact that $\mu'$
 and $\phi'$ satisfy that same equation
 \eqref{eq:z-rho-system-direct}, we obtain
 \eq{ 2\left(\mu^{-8/3}\mu'^2U'\right)' &=-\alpha\mu'\phi'(V-U),\\[6pt] \left(\phi'^2V'\right)' &=\mu'\phi'(V-U), \qquad \alpha=18a^{-2/3}. }{UV}
 The fact that both equations involve only the difference $V-U$ motivates the definition of $d=U-V$.
 Moreover, the special structure of this system allows us to reduce it to a scalar Sturm--Liouville equation
 for $d$. Indeed, multiplying the second equation in \eqref{UV} by $\alpha$ and adding the two equations and integrating gives
 \eq{
 2\mu^{-8/3}\,\mu'^2U'+\alpha\,\phi'^2V'=C,
 }{Ce}
 where $C$ is a constant.
  Because $\mu'^2U'=\mu'z'-\mu''z$ and $\phi'^2V'=\phi'\rho'-\phi''\rho$ both go to zero as $x\rightarrow\infty$, we have that $C=0$.
 To obtain an equation for $d$, we first substitute $V'=U'-d'$ into \eqref{Ce} with $C=0$. We solve the resulting equation for $U'$. We substitute this expression for $U'$ into the first equation of \eqref{UV} and obtain:
\begin{equation}\label{eq:d-equation-direct}
-(Pd')'+qd=0,
\end{equation}
where
\begin{equation}\label{eq:Pq-direct}
P=
\frac{2\alpha\mu^{-8/3}\mu'^2\phi'^2}
{2\mu^{-8/3}\mu'^2+\alpha\phi'^2},
\qquad
q=\alpha\mu'\phi'.
\end{equation}
Thus $P,q>0$ on $(0,\infty)$.

We use the definition of $d$ given in \eqref{eq:d-direct} and the properties of $z$ and $\rho$ given above to compute
{\begin{equation}\label{eq:d-expansion-direct}
d(x)
=\frac{C_*}{x}+\frac{\Delta}{\alpha \phi''(0)}+O(x),
\qquad
C_*=-\frac1{\alpha \phi''(0)}+\frac{z(0)}{\mu''(0)}>0.
\end{equation}}
In particular, $d$ is positive near the origin. The exponential decay asymptotics of $(z,\rho)$, $(\mu',\phi')$ and their derivatives, and the definitions of $P$ in \eqref{eq:Pq-direct} and $d$ in \eqref{eq:d-direct} imply
\begin{equation}\label{eq:d-boundary-infinity} \lim_{x\to\infty}P(x)d(x)d'(x)=0. \end{equation}

To justify this limit more precisely, we use the definitions
of $P$ in \eqref{eq:Pq-direct} and $d$ in
\eqref{eq:d-direct} to compute
$$
\begin{aligned}
Pdd'
={}&
\frac{2\alpha\mu^{8/3}(c-\phi^2)^5}
{18a^2\mu^{8/3}\phi^2+\alpha(c-\phi^2)^5}
\left(
\frac{3a\phi}{(c-\phi^2)^{5/2}}\rho-z
\right)
\\[8pt]
&\times
\left[
\frac{3a\phi}{(c-\phi^2)^{5/2}}\rho'
-z'
-\frac{3a\phi}{(c-\phi^2)^{5/2}}
\frac{\phi''}{\phi'}\rho
+\frac{\mu''}{\mu'}z
\right],
\qquad \alpha=18a^{-2/3}.
\end{aligned}
$$
Then \eqref{eq:d-boundary-infinity} follows from the
following facts:
(i) $z,\rho,z',\rho'\to0$ as $x\to\infty$,
since the definitions in \eqref{zrd} and the fact that
$(z,\rho)$ solves \eqref{eq:z-rho-system-direct}
imply that $z,\rho\in H^2(0,\infty)$;
(ii) $\phi,\mu\to k$ as $x\to\infty$, with $0<k^2<c$,
by Theorem \ref{exth};
(iii) $\phi''/\phi'$ and $\mu''/\mu'$ remain bounded
as $x\to\infty$. Indeed, using the traveling-wave
quadratures \eqref{eq:1.5} and \eqref{eq:1.3},
together with their derivatives, we can write
$\phi'$, $\phi''$, $\mu'$, and $\mu''$ in terms of $\phi$.
This implies that these
derivatives decay at the same leading exponential
rate as $\phi-k$.

Now let us show that $d$ does not have a positive zero. Suppose that $d(x_0)=0$ for some $x_0>0$.
Multiplying \eqref{eq:d-equation-direct} by $d$
and integrating by parts over $(x_0,R)$ gives
\[
\int_{x_0}^{R}\left[P(d')^2+qd^2\right]dx
= P(R)d(R)d'(R),
\]
since $d(x_0)=0$. Letting $R\to\infty$ and
using \eqref{eq:d-boundary-infinity}, we obtain
\[
\int_{x_0}^{\infty}
\left[P(d')^2+qd^2\right]dx=0.
\]
This is a contradiction since $P,q>0$ on
$(0,\infty)$. Therefore
$$d(x)>0,\qquad x>0.$$

Having established that $d>0$, we now compare $d$ with a positive strict supersolution in order to determine the sign of the derivative of the ratio $d/h$, which, by the expansion at the origin, as we will see below, determines the sign of $\Delta$.
Set
\eq{
h=-\frac1{\phi'}>0,
\qquad
\mathscr L f\equiv -(Pf')'+qf.
}{hdef}
A direct calculation gives{
$$
\mathscr Lh
=-\frac{18}{ca^{2/3}}\phi\phi'(\mu+3\phi)>0,\;\;x>0.
$$}
Thus $\mathscr Ld=0$ and $\mathscr Lh>0$. {{Furthermore, since $h$ has the same leading singular
behavior as $d$ at the origin, as given in
\eqref{eq:d-expansion-direct}, the ratio $d/h$ is regular
at $x=0$. Moreover, as we will see below, the first derivative
of this ratio at the origin contains precisely the quantity
$\Delta$ whose sign we wish to determine.
Since the derivative of $d/h$ is related to the Wronskian
of $d$ and $h$, we define the weighted Wronskian}}
\begin{equation}\label{WW} W=P(hd'-dh'). \end{equation}
The same asymptotics discussed before \eqref{eq:d-boundary-infinity} give
\begin{equation}\label{eq:Wronskian-infinity-direct} \lim_{x\to\infty}W(x)=0. \end{equation}
Indeed, substituting the definitions
of $P$ in \eqref{eq:Pq-direct} and $d$ in
\eqref{eq:d-direct} to compute $W$, we find
\eqnn{
W=
\frac{2\alpha\mu^{-8/3}(\mu')^2}
{2\mu^{-8/3}(\mu')^2+\alpha(\phi')^2}
\left[
\rho'
-\frac{\phi'}{\mu'}z'
+\frac{\phi'}{\mu'}
\left(
\frac{\mu''}{\mu'}-\frac{\phi''}{\phi'}
\right)z
\right].
}
Using the boundedness of  $\phi'/\mu'$, $\phi''/\phi'$, and $\mu''/\mu'$,
together with the decay of $z$,$z'$, and $\rho'$, gives the stated limit \eqref{eq:Wronskian-infinity-direct}.

Differentiating and using $\mathscr Ld=0$ gives
\[ W' =h(Pd')'-d(Ph')' =qhd-d(qh-\mathscr Lh) =d\,\mathscr Lh. \]
Consequently,
\begin{equation}\label{eq:Wronskian-derivative-direct} W'=d\,\mathscr Lh>0. \end{equation}
It follows from \eqref{eq:Wronskian-infinity-direct} and \eqref{eq:Wronskian-derivative-direct}
 that
$$
W(x)=-\int_x^\infty d(s)\mathscr Lh(s)\,ds<0,
\qquad x>0.
$$
Consequently, from \eqref{WW}, it follows that
\begin{equation}\label{eq:ratio-monotonicity-direct}
\left(\frac dh\right)'
=\frac{W}{Ph^2}<0,\;\;x>0.
\end{equation}

It remains to evaluate this expression at the origin.
It follows from \eqref{eq:d-expansion-direct} and \eqref{hdef} that
\begin{equation}\label{eq:ratio-origin-expansion-direct}
\frac{d(x)}{h(x)}
=-C_*\phi''(0)-\frac{\Delta}{\alpha}x+O(x^2).
\end{equation}
From the expressions for $P$ and $h$ given in \eqref{eq:Pq-direct} and \eqref{hdef}, the asymptotics at the origin show that $Ph^2$ has a finite, strictly positive limit as $x\to0^+$. Since $W$ is increasing and strictly negative on $(0,\infty)$, its limit at the origin exists and is strictly negative, possibly equal to $-\infty$. However, if $W(x)\to-\infty$, then \eqref{eq:ratio-monotonicity-direct} implies that $(d/h)'\to-\infty$ as $x\to0^+$. This contradicts the finite right derivative of $d/h$ at the origin given by \eqref{eq:ratio-origin-expansion-direct}, since the limit of $(d/h)'$  must equal this right derivative. Therefore, $W(0^+)$ is finite and strictly negative. Hence, \[ \lim_{x\to0^+}\left(\frac{d}{h}\right)'<0. \] Comparing with \eqref{eq:ratio-origin-expansion-direct}, we conclude that $\Delta>0$.
Therefore, the perturbation to $A$ in
\eqref{eq:even-from-A-direct} does not create a nonpositive eigenvalue and we have
\begin{equation}\label{eq:even-index-upper-direct}
n(\mathcal L_{\rm even})\leq1,
\qquad
\ker\mathcal L_{\rm even}=\{0\}.
\end{equation}

It remains to show that a negative direction exists. The expression \eqref{eq:1.17}, taken from \cite{EhrmanJohnsonLafortune2024}, together with Theorem \ref{thm:slope}, which we prove in Section \ref{sec:slope}, shows that the Vakhitov--Kolokolov condition \eqref{VK} holds. This condition implies that the quadratic form $\langle \mathcal L^{-1}v,v\rangle$ is negative for some $v\in L^2(\mathbb{R})$. Consequently, $\mathcal L$ has at least one negative direction.

Combining this with  \eqref{eq:odd-final-concrete} and \eqref{eq:even-index-upper-direct} concerning $\mathcal L_{\rm odd}$ and $\mathcal L_{\rm even}$, we conclude
$$
{
n(\mathcal L)=n(\mathcal L_{\rm even})=1,
\qquad
\ker\mathcal L=\ker\mathcal L_{\rm odd}=\rm{span}\{\mu'\}.
}
$$

\section{{Proof of Theorem~\ref{thm:slope}}}
\label{sec:slope}

We now study
\[
{\mathcal{F}_c(k)}=F(\mu(\cdot;k,c)),
\]
where ${\mathcal{F}_c(k)}$ is given in \eqref{eq:1.16}.
Our goal is to prove Theorem~\ref{thm:slope}, that is that ${\mathcal{F}_c>0}$ and ${\mathcal{F}_c'<0}$; these two signs immediately imply the required slope inequality for \(k^{-2}{\mathcal{F}_c(k)}\).

{{We first observe that the velocity $c$ can be scaled to 1 by introducing the following change of variables in the traveling wave equation \eqref{TW}
\eq{
u\to \sqrt{c}\,u,\quad t\to t/c.
}{change}
Thus the stability property only needs to be proven for $c=1$. To explicitly show this for the specific goal we have here in this section,
since the change of variables \eqref{change} takes a solution with a velocity $c>0$ to the solution for $c=1$, we have, from the expression for $F$ given in \eqref{eq:1.13},  that
$$
 {\mathcal{F}_c(k)= c \mathcal{F}_1(\kappa)},\quad \kappa\equiv \frac{k}{\sqrt{c}}.
$$
Thus proving that ${\mathcal{F}_1>0}$ and ${\mathcal{F}_1'<0}$ for $c=1$ proves it for all other values of $c$.}}

The quadrature obtained in \cite[Equation 4.14]{EhrmanJohnsonLafortune2024} is
\begin{equation}
{\mathcal{F}_1(k)}
=
2
\int_k^{\phi_M}
\left[
\frac{a\phi}{(1-\phi^2)^{3/2}}
-
\frac{3k^{4/3}a^{2/3}}{1-\phi^2}
+
2k^2
\right]
\frac{d\phi}
{\sqrt{2(E-\mathbb{V}(\phi;a,1))}},
\label{eq:3.4}
\end{equation}
where
\[
\mathbb{V}(\phi;a,1)=-\frac{1}{2}\phi^2+\frac{a\phi}{\sqrt{1-\phi^2}},
\]
{{$a$ and $E$ are given in \eqref{eq:1.6} and $\phi_M$ is the maximum value attained by $\phi$, which is found by setting the RHS of Equation \eqref{eq:1.5} to zero, that is by solving the $E-\mathbb{V}=0$.}}

Introduce
$$
q=\frac{k}{\sqrt{1-k^2}},
\qquad
p=\frac{\phi}{\sqrt{1-\phi^2}}.
$$
Then, since $0<k<1/2$ from {{Theorem \ref{exth}}} about the existence of the solution, we have
\eq{
0<q<\frac1{\sqrt3},
\qquad
k=\frac q{\sqrt{1+q^2}},
\qquad
\phi=\frac p{\sqrt{1+p^2}}.
}{qcond}
A direct algebraic reduction gives
\begin{equation}
2(E-\mathbb{V})
=
\frac{(p-q)^2(1-q^2-2pq)}
{(1+p^2)(1+q^2)^2}.
\label{eq:3.6}
\end{equation}

The {{other factor in the integrand in \eqref{eq:3.4} becomes}}
$$
\begin{aligned}
&
\frac{a\phi}{(1-\phi^2)^{3/2}}
-
\frac{3k^{4/3}a^{2/3}}{1-\phi^2}
+
2k^2
\\
&\qquad=
\frac{
q(p-q)
(p^2-2pq-2q^2+1)
}
{(1+q^2)^2}.
\end{aligned}
$$
{{Setting $E-\mathbb{V}=0$ in \eqref{eq:3.6} gives $p=q$, corresponding to the endstate $\phi=k$, or $p=(1-q^2)/(2q)$, corresponding to the maximum of $\phi$.}}
Consequently,
\begin{equation}
{\mathcal{F}_1(q)}
=
\frac{2q}{1+q^2}
\int_q^{\frac{1-q^2}{2q}}
\frac{
p^2-2pq-2q^2+1
}
{
(1+p^2)\sqrt{1-q^2-2pq}
}
\,dp.
\label{eq:3.9}
\end{equation}

Set
\eq{
y=\sqrt{1-q^2-2qp},
\qquad
{B}=\sqrt{1-3q^2}.
}{Bdef}
{{This change of variables removes the square root in \eqref{eq:3.9} and transforms the integration interval into $[0,{B}]$.}}
Then
$$
{\mathcal{F}_1(q)}
=
\frac{2}{1+q^2}
\int_0^{B}
R(y,q)\,dy,
$$
where
$$
R(y,q)
=
1
+
\frac{2q^2(y-1)}
{q^2+(y-1)^2}
-
\frac{2q^2(y+1)}
{q^2+(y+1)^2}.
$$
Direct integration yields
$$
{\mathcal{F}_1(q)}
=
\frac{2}{1+q^2}
\left[
{B}
+
q^2
\log
\frac{(1-{B})(2-{B})}
{(1+{B})(2+{B})}
\right],
$$
{{which we can write in terms of ${B}$ given in \eqref{Bdef} as
\begin{equation}
{\mathcal{F}_1(B)}
=
\frac{2}{4-{B}^2}
\left[
3{B}
+(1-{B}^2)\log
\frac{(1-{B})(2-{B})}
{(1+{B})(2+{B})}
\right].
\label{eq:3.14}
\end{equation}
Differentiating \eqref{eq:3.14} gives
\begin{equation}
{\frac{d\mathcal{F}_1}{d{B}}}
=
\frac{6{B}}
{(4-{B}^2)^2}
\left[
3{B}-2\log
\frac{(1-{B})(2-{B})}
{(1+{B})(2+{B})}
\right]
>0,
\label{eq:3.16}
\end{equation}
where the claim about positivity follows because $0<{B}<1$ by \eqref{qcond} and \eqref{Bdef}, so the logarithm is negative. Moreover, ${\mathcal{F}_1(0)=0}$. Thus ${\mathcal{F}_1>0}$ and ${\mathcal{F}_1'<0}$ follow from \eqref{eq:3.16} and
\[
\frac{d{B}}{dq}=-\frac{3q}{{B}}<0,
\qquad
\frac{dq}{dk}=(1-k^2)^{-3/2}>0.
\]}}
\qed

\section{Discussions and conclusions}
\label{sec:stability}
In this paper, we proved Theorems \ref{thm:spectral} and \ref{thm:slope}, which were the two remaining analytical results needed to establish the orbital stability of the one-solitons in \cite{EhrmanJohnsonLafortune2024}. In that paper, the authors provided only numerical evidence supporting these two results. Our results therefore complete the analytical proof of orbital stability, stated in the following corollary. This corollary is taken from \cite[Theorem 4.5]{EhrmanJohnsonLafortune2024}, but the two assumptions corresponding to Theorems \ref{thm:spectral} and \ref{thm:slope} are now proved.

\begin{corollary}
\label{cor:stability}
Fix $c>0$ and let $\mu(\cdot;k)$ be a smooth solitary wave solution of the Novikov equation as constructed in Theorem \ref{exth}
for some $k\in(0,\sqrt{c}/2)$.
Given any $\epsilon>0$ sufficiently small there exists a constant $C=C(\epsilon)>0$ such that if $v\in H^1(\RM)$ with $\|v\|_{H^1}\leq\epsilon$ and
if $m(\cdot,t)$ is a solution of \eqref{eq:1.2} for some interval of time with initial condition $m(\cdot,0)=\mu+v$, then $m(\cdot,t)$ may
be continued to a solution for all $t>0$ such that
\[
\sup_{t>0}\inf_{x_0\in\RM}\left\|m(\cdot,t)-\mu(\cdot-x_0;k)\right\|_{H^1}\leq C\|v\|_{H^1}.
\]
\end{corollary}

Other works on peakon equations have obtained stability criteria that were verified only numerically or whose verification remained open. In \cite{LafortunePelinovsky2022}, the authors obtained a stability criterion for smooth solitary waves of the $b$-family, which they verified analytically for $b=2,3$ and numerically for other values of $b>1$. The authors of \cite{LiLiuLongYang2024} subsequently verified the criterion analytically using dynamical systems tools. The three papers \cite{EhrmanJohnson2024}, \cite{GeyerMartinsPelinovskyNatali2022}, and \cite{GeyerPelinovsky2024} obtained stability criteria for smooth periodic solutions of, respectively, the $b$-family, the Camassa--Holm equation, and the Degasperis--Procesi equation. In the first paper, verification of the criteria was left for future work. In the other two papers, the criteria were verified numerically, with additional analytical verification near the boundary of the existence region in \cite{GeyerPelinovsky2024}.

 In previous works on the stability of smooth solitary waves of peakon equations, different methods have been used to establish
the spectral properties of the linearized operators. In the case of the DP equation \cite{LiLiuWu2020,LiLiuWu2023} and the Fornberg--Whitham
equation \cite{DengLafortuneLiu2026}, the Hessian takes the form of a pseudodifferential operator of order zero, with a nonlocal contribution
of order $-2$. The spectral analysis in these works relies on transforming the eigenvalue problem into a form where oscillation arguments can
be applied, including the Pr\"ufer-angle shooting method \cite{KrugerTeschl2008}. In the case of the $b$-family \cite{LafortunePelinovsky2022},
the CH equation \cite{ConstantinStrauss2002}, and the modified CH \cite{DengLafortuneLiu2026mCH,LiLiuZhu2024}, again for smooth solitary waves, the Hessian takes the form of a Sturm--Liouville operator.
The authors use classical Sturm--Liouville oscillation theory to establish that the operator has exactly one negative eigenvalue. What makes
our spectral analysis different is that our Hessian is a pseudodifferential operator of order two, with a nonlocal contribution of order $-2$.
Consequently, the methods used in the previous works cannot be applied directly. We therefore combine techniques from dynamical systems
and functional analysis to establish the spectral properties in Theorem \ref{thm:spectral}, namely that the kernel is one-dimensional and that the
operator has exactly one negative eigenvalue.

 Our spectral analysis relies on dividing the eigenvalue problem into two sectors: the odd sector,
where we use a ground-state transformation, and the even sector, where we use a rank-one perturbation
and a comparison argument between a solution and supersolution of a Sturm-Liouville problem.  It would be interesting to investigate whether the methods developed here could be applied
to other peakon-type equations whose Hessians contain both differential and nonlocal terms.

\section*{Acknowledgements}

The research of X.~Deng was partially supported by the National Science Foundation under Grant No.12571172.
 The work of S. Lafortune was partially supported by the National Science Foundation under Grant No. DMS-2606586.

\end{document}